\ifdefined\pdfminorversion\pdfminorversion=7\relax\fi
\ifdefined\pdfsuppresswarningpagegroup\pdfsuppresswarningpagegroup=1\relax\fi
\documentclass[11pt,a4paper]{article}

\usepackage[T1]{fontenc}
\usepackage{lmodern}
\usepackage[margin=1in]{geometry}
\usepackage{amsmath,amssymb,amsthm}
\usepackage{graphicx}
\graphicspath{{./figures/}}
\usepackage{booktabs}
\usepackage{xcolor}
\usepackage{microtype}
\usepackage[round,authoryear]{natbib}
\usepackage[hidelinks]{hyperref}
\hypersetup{
  pdftitle={Boundary effects and graph design in boosted Chatterjee rank tests},
  pdfauthor={Leheng Cai, Xu Guo and Liping Zhu}
}
\allowdisplaybreaks[1]

\theoremstyle{plain}
\newtheorem{theorem}{Theorem}
\newtheorem{proposition}{Proposition}
\newtheorem{corollary}{Corollary}

\theoremstyle{remark}
\newtheorem{remark}{Remark}
\theoremstyle{plain}

\numberwithin{equation}{section}

\newcommand{\E}{\mathrm{E}}
\newcommand{\prb}{\operatorname{pr}}
\newcommand{\var}{\operatorname{var}}

\newcommand{\Cov}{\operatorname{cov}}
\newcommand{\ind}{\mathbf{1}}
\newcommand{\sig}{\sigma_{n,M}}
\newcommand{\kap}{\kappa_{n,M}}
\newcommand{\rate}{r_{n,M}}
\newcommand{\dto}{\xrightarrow{\mathrm{d}}}

\newcommand{\cE}{\mathcal E}
\newcommand{\Gnew}{\mathcal G^{\mathrm{NEW}}_{n,M}}

\title{Boundary effects   and graph design 
in boosted\\ Chatterjee rank tests}

\author{Leheng Cai$^1$, Xu Guo$^2$ and Liping Zhu$^3$\\[1em]
 {\small\it $^1$Department of Statistics and Data Science, Tsinghua University}\\
 {\small\it $^2$School of Statistics, Beijing Normal University}\\
  {\small\it $^3$Institute of Statistics and Big Data, Renmin University of China}}
\date{}

\begin{document}
\maketitle

\begin{abstract}
Building on the elegant rank correlation of \cite{Chatterjee2021}, \cite{LinHan2023} proposed novel boosted rank tests that can  improve the detection of weak dependence. We show that their treatment of boundary observations introduces additional variation under independence and linear signals under local alternatives. These signals can enhance power under Gaussian alternatives, vanish by symmetry or even drive power to zero under certain   non-Gaussian alternatives. For Gaussian alternatives, we confirm the detection boundary conjectured by \cite{LinHan2023} up to a logarithmic factor and show that it varies nonmonotonically with neighbourhood size. We establish joint Gaussian limits for the boosted statistic and its response-reflected counterpart throughout the range of diverging sublinear neighbourhood sizes, yielding analytic calibration and explicit limiting power functions. Motivated by these findings, we develop a general framework for rank tests on regular comparison graphs. Degree regularity eliminates both boundary contributions and yields a unified detection boundary of order \((nd_n)^{-1/4}\) for local regular graphs of degree \(d_n=o(n)\). We construct a special regular graph that attains the minimum bandwidth and asymptotically minimises every fixed positive moment of comparison distance. Numerical studies demonstrate the power advantages of the proposed test under various dependence structures.
\end{abstract}

\par\medskip

\section{Introduction}\label{sec:introduction}
The innovative rank correlation proposed by
\citet{Chatterjee2021} provides an elegant and strongly
consistent estimator of the copula-based dependence
measure of \citet{DetteSiburgStoimenov2013} for continuous
margins. This measure quantifies the extent to which
one variable is a function of another and vanishes
precisely under independence.
Its simple construction, based on comparing responses at
neighbouring covariate ranks, and its distribution-free null distribution
for continuous margins make it particularly attractive for nonparametric
testing of independence. However, the use of a single nearest neighbour
can limit its power against weak dependence. To address this limitation, \citet{LinHan2023} introduced
a novel boosted version that compares each observation
with its $M$ nearest neighbours to the right.
A central question is how the choice of $M$ affects
the detection of dependence.

For bivariate Gaussian alternatives, \citet{LinHan2023} proposed
a detection boundary and established consistency above it.
They also established nonconsistency below this boundary at
sufficiently small significance levels when $M=o(n^{1/4})$.
In their Remark~15, they posed the intriguing conjecture
that the latter conclusion extends to the range
$M/\log n\to\infty$ and $M(\log n)^{3/2}/n\to0$.
We show that the treatment of missing neighbours at the
boundary of the ordered sample gives rise to an additional
logarithmic factor in the conjectured detection boundary.
When a right neighbour is unavailable, the observation itself is
used in its place. This convention generates a linear signal
that is amplified by Gaussian tails. Our analysis yields a
refinement of the conjectured boundary that preserves its
polynomial exponents and incorporates an additional factor of
$\{\log(n/M)\}^{-1/2}$ in the linear-signal component.
Consequently, the boosted test is consistent against certain
alternatives below the conjectured rate. The refined boundary
also reveals a nonmonotone dependence of detection ability on
the neighbourhood size.

Beyond the detection boundary conjecture,  we extend the central limit theorem of \citet{LinHan2023} under independence, which requires $M=o(n^{1/4})$, to the full range $M\to\infty$, $M=o(n)$. More importantly, we establish the joint asymptotic distribution of the boosted statistic and its response-reflected counterpart. This joint limit reveals a transition from quadratic to boundary-dominated fluctuations as $M$ increases beyond the order of $n^{1/2}$, and provides an analytic calibration for their maximum.

On the other hand, the conjecture of \citet{LinHan2023} concerns Gaussian alternatives, leaving open the question of how the boosted test behaves under other forms of dependence. We establish the joint asymptotic distribution of the original and response-reflected statistics under a broad class of local alternatives including Gaussian, Farlie–Gumbel–Morgenstern (FGM) and cosine copulas. Our analysis reveals that boundary effects need not be beneficial: under certain smooth non-Gaussian alternatives, the power of the test can even tend to zero. For Gaussian alternatives and, more generally, for alternatives with nonnegative common boundary drift, our results go beyond the original conjecture by providing a complete characterization of local power. Specifically, we derive an explicit limiting power function: power tends to one above the detection boundary and to the nominal significance level below it, and remains asymptotically bounded away from both the nominal level and one at   the boundary.
To complement  the recent study of Chatterjee's rank correlation
under Student-$t$ dependence by \citet{Fuchs2026}, we further establish
a two-parameter local-power theory for the boosted test, revealing
distinct logarithmic gains in detecting dependence arising from
correlation and from a shared random scale.

These findings motivate the use of regular comparison graphs, in which
each observation participates in the same number of comparisons. Degree
balance removes both the additional boundary contribution to the null
variance and the linear drift under local alternatives, while retaining
the quadratic signal on local graphs. Our statistic is a regular-graph
specialisation of the graph-based rank measures studied by
\citet{DebGhosalSen2020}; its rank-distance representation is also related
to the work of \citet{Zhang2026}. We derive exact null variances and
cross-covariances for arbitrary deterministic simple regular graphs and
establish joint Gaussian limits for sublinear degrees. 
We further show that the proposed statistic is a strongly
consistent estimator of Chatterjee's population rank
correlation for every joint distribution with continuous
margins if and only if the average normalised comparison
distance tends to zero. 
Under suitable
copula path and locality conditions, the resulting detection boundary is
$(nd_n)^{-1/4}$, where $d_n$ is the common degree. At matched comparison
degrees, this improves upon the detection rates of the original boosted
test for the Gaussian, Farlie--Gumbel--Morgenstern and cosine alternatives
when $n^{1/2}=o(M)$ and $M=o(n)$. It also restores consistency under the
adverse copula local alternative in the regime where the original test has vanishing
power.

Although regular graphs of the same degree have identical null variances,
their choice of edges affects how much of the dependence signal is
retained. We construct a special regular graph by modifying the band of
nearest-neighbour comparisons near the two ends of the ordered sample. For admissible sample and neighbourhood sizes, our construction
attains the minimum bandwidth among all simple regular graphs of
the same degree and asymptotically minimises every fixed positive
moment of comparison distance as $M/n\to0$. H\"older continuity of
conditional distribution perturbations links these locality criteria
to bounds on quadratic signal loss, with an exact worst-case
characterisation over a Lipschitz class. Moreover, the disjoint clique
graph underlying the BRACE estimator of \citet{NgouLiLinCai2026} is a
special case of our general regular-graph framework. Although both graphs attain the minimum bandwidth at matched
degrees, the proposed graph achieves a strictly smaller leading
constant for every fixed positive moment of comparison distance
as $M\to\infty$ with $M=o(n)$.

The remainder of the paper is organised as follows. Section~\ref{sec:null}
establishes the null distribution of the boosted statistic and its
response-reflected counterpart. Section~\ref{sec:local-power} develops the
local-power theory along copula paths and resolves the Gaussian detection
boundary conjecture. Section~\ref{gr:sec:graphs} studies regular comparison
graphs and their optimal design. Section~\ref{sec:numerical} reports
numerical studies, and Section~\ref{sec:discussion} concludes with a
discussion. All proofs are given in Appendices~A--E.

\section{Boundary effects under independence}\label{sec:original}
\label{sec:null}

\subsection{The statistic and response reflection}

Let $(X_i,Y_i)$, $i=1,\ldots,n$, be independent observations from a common
distribution with continuous margins. Order the observations by $X$ and
write $R_i$ for the response rank at the $i$th ordered position. For an
integer $1\le M<n$, set $j_m(i)=i+m$ when $i+m\le n$ and $j_m(i)=i$
otherwise, for $m=1,\ldots,M$. The boosted statistic is
\begin{equation}
 \xi^+_{n,M}=-2+
 \frac{6}{(n+1)\{nM+M(M+1)/4\}}
       \sum_{i=1}^n\sum_{m=1}^M\min(R_i,R_{j_m(i)}).
 \label{eq:statistic}
\end{equation}
Replacing every $R_i$ by $n+1-R_i$ gives $\xi^-_{n,M}$. An appealing feature of the test of
\citet{LinHan2023} uses their maximum
$T_{n,M}=\max(\xi^+_{n,M},\xi^-_{n,M})$. Throughout, we use $\prb_0$, $\E_0$, $\var_0$ and $\Cov_0$
to denote probability, expectation, variance and covariance
under independence, respectively. Subscripts indexing a copula
refer to the corresponding alternative distribution. We write $a\vee b=\max(a,b)$ and
$a\wedge b=\min(a,b)$.

The genuine comparisons form the band graph
\[
 \cE=\{\{i,j\}:1\le i<j\le n,\ j-i\le M\}.
\]
Its degrees, the numbers of substituted neighbours, and the resulting
degree imbalance are
\begin{equation*}
 d_i=\min(M,i-1)+\min(M,n-i),\quad b_i=(M+i-n)_+,\quad
 v_i=d_i+2b_i-2M.
\end{equation*}
When $2M<n$, the nonzero $v_i$ form opposite triangular weights at the
two ends. The identity $\min(r,s)=(r+s-|r-s|)/2$ gives
\begin{equation*}
 \begin{split}
 \xi^\pm_{n,M}&=K_{n,M}\pm J_{n,M},\quad
 T_{n,M}=K_{n,M}+|J_{n,M}|,
 \quad J_{n,M}=
 \frac{3\sum_i v_iR_i}{(n+1)\{nM+M(M+1)/4\}},\\
 K_{n,M}&=-2+\frac{3nM}{nM+M(M+1)/4}
 -\frac{3\sum_{\{i,j\}\in\cE}|R_i-R_j|}
       {(n+1)\{nM+M(M+1)/4\}}.
 \end{split}
\end{equation*}
Response reflection leaves $K_{n,M}$ unchanged and reverses the sign of
$J_{n,M}$. These two components will separate the common and opposite
boundary drifts under local alternatives.

\subsection{The joint null distribution}

Define the leading null variance
\begin{equation*}
 \sig^2=\frac{2}{5nM}+\frac{8M}{15n^2}.
\end{equation*}
The null central limit theorem of \citet{LinHan2023} assumes
$M=o(n^{1/4})$. The next theorem extends the range and identifies the
joint limit induced by response reflection.

\begin{theorem}\label{thm:null}
Suppose that $X$ and $Y$ are independent with continuous margins,
$M\to\infty$ and $M=o(n)$. Then, for $s\in\{+,-\}$,
\[
 \E_0\xi^s_{n,M}=0,\qquad
 \var_0(\xi^s_{n,M})\sim\sig^2,\qquad
 \xi^s_{n,M}/\sig\dto N(0,1).
\]
If $M^2/n\to\lambda\in[0,\infty]$, then
\begin{equation}
 \sig^{-1}\begin{pmatrix}\xi^+_{n,M}\\\xi^-_{n,M}\end{pmatrix}
 \dto N_2\left\{0,
       \begin{pmatrix}1&r_\lambda\\r_\lambda&1\end{pmatrix}\right\},
 \qquad r_\lambda=\frac{6-7\lambda}{6+8\lambda},\quad
 r_\infty=-\frac78.
 \label{eq:jointnull}
\end{equation}
At $\lambda=0$, the limiting vector is $(Z,Z)$ for $Z\sim N(0,1)$.
\end{theorem}

Under independence, the response ranks can be represented by independent
uniform variables. A Hoeffding decomposition of the rank sum $S$ in
\eqref{eq:statistic} gives
\[
 S-\E_0S=L_\partial+nQ_\circ+R_{n,M},\qquad
 \E_0R_{n,M}^2\le C(nM^4+n^2M^2+n^2M),
\]
where $\var_0(L_\partial)\sim2n^2M^3/135$ and
$\var_0(nQ_\circ)\sim n^3M/90$. Here $L_\partial$ is a linear
projection on boundary observations and $Q_\circ$ is a canonical
quadratic sum over interior comparisons. They depend on disjoint
collections of uniforms and are independent. The remainder is negligible
throughout $M\to\infty$, $M=o(n)$. This decomposition also identifies
the response-reflected limit, beyond a scalar normal approximation for
a permutation statistic \citep{PhamMocksSroka1989}.

The quadratic component is unchanged by reflection, while the two
boundary projections have correlation $-7/8$. Thus, the standardized
statistics are asymptotically identical when $M=o(n^{1/2})$; both
components contribute when $M\asymp n^{1/2}$; and the boundary
projections dominate when $n^{1/2}=o(M)$. Nearly linear choices such as
$M=\lfloor n/(\log n)^2\rfloor$ are also included.

\subsection{The byproduct: an analytic calibration}

For $B$ independent uniform rank permutations, generated independently
of the data, let $T^{(1)}_{n,M},\ldots,T^{(B)}_{n,M}$ be the corresponding
null statistics. The original test rejects when
\begin{equation}
 p_{n,M,B}=
 \frac{1+\sum_{b=1}^{B}\ind\{T^{(b)}_{n,M}\ge T_{n,M}\}}{B+1}
 \le\alpha.
 \label{eq:test}
\end{equation}
This test is distribution-free under independence. Here and below,
$B=B_n\to\infty$ when an asymptotic power assertion concerns
\eqref{eq:test}.

We note that a direct consequence of our Theorem \ref{thm:null} is that
the test can be calibrated analytically without permutations.
For independent standard normal variables $Z_0,Z_1$, put
\begin{equation*}
 G_w=\sqrt{1-15w/16}\,Z_0+\sqrt{15w/16}\,|Z_1|,
 \qquad 0\le w\le1,
\end{equation*}
and let $c_\alpha(w)$ be its $(1-\alpha)$ quantile. Theorem~\ref{thm:null}
gives $T_{n,M}/\sig\dto G_w$ whenever $4M^2/(3n+4M^2)\to w$.
The associated analytic test satisfies
\begin{equation}
 \prb_0\{T_{n,M}>\sig c_\alpha(4M^2/(3n+4M^2))\}\to\alpha
 \label{eq:calibration}
\end{equation}
for every fixed $\alpha\in(0,1)$, whether or not the ratio converges.
The limiting cdf is continuous and strictly increasing. Its
one-dimensional integral and the quantile argument appear in
Appendix~B.
Both calibrations have the same local
power under the conditions below.

\section{Local power analysis}
\label{sec:local-power}
\label{sec:boundary}
\label{sec:copulas}

\subsection{Asymptotic distribution under local alternatives}
\label{up:sec:paths}

To describe local alternatives, let $c_\theta$ be copula densities  for $\theta$ near zero, with $c_0=1$.
For a fixed nonzero $h\in L^3((0,1)^2)$, suppose
\begin{equation}
 \|c_\theta-1-\theta h\|_3\le C\theta^2,
 \qquad |\theta|\le\theta_0.
 \label{up:eq:path-expansion}
\end{equation}
Here and below, the norms of copula scores use Lebesgue measure on
$(0,1)^2$.
Besides, suppose that $z\mapsto c_\theta\{\Phi(z),v\}$ is locally
absolutely continuous for almost every $v$, and let
\begin{equation}
 \ell_\theta(z)=\int_0^1
       \left|\frac{\partial}{\partial z}
                  c_\theta\{\Phi(z),v\}\right|\,dv,
 \qquad
 \int_{\mathbb R}\ell_\theta(z)^2\phi(z)\,dz\le C\theta^2.
 \label{up:eq:path-variation}
\end{equation}
We require $\ell_\theta$ to be locally essentially bounded. The constants
in these conditions may depend on the path, but are uniform for small
$|\theta|$.
For a bounded score that is Lipschitz in $u$  (uniformly in
$v$), the linear path $c_\theta=1+\theta h$ satisfies both conditions, and
the Gaussian copula also satisfies them, as verified in Appendix~A.3.

Define
\begin{align*}
 H_h(u,v)&=\int_0^v h(u,t)\,dt,
 &m_h(u)&=\int_0^1vh(u,v)\,dv,\\
 g_h(u)&=\frac12\int_0^1v(1-v)h(u,v)\,dv,
 &c_h&=6\int_{(0,1)^2}H_h(u,v)^2\,du\,dv>0.
\end{align*}
Recall the weights $d_i,b_i,v_i$ defined in Section~\ref{sec:null}, and let
$U_{(1)}<\cdots<U_{(n)}$ be uniform order statistics. The finite-sample
boundary coefficients are
\begin{equation}
 \begin{split}
 \kappa^o_{n,M}(h)
 &=\frac{3n\sum_i v_i\E\{m_h(U_{(i)})\}}
 {(n+1)\{nM+M(M+1)/4\}},\\
 \kappa^e_{n,M}(h)
 &=\frac{6n\sum_i(d_i-2M)\E\{g_h(U_{(i)})\}}
 {(n+1)\{nM+M(M+1)/4\}}.
 \end{split}
 \label{up:eq:boundary-coefficients}
\end{equation}
Here, the superscripts refer to their parity under response reflection. The
odd coefficient shifts $J_{n,M}$, whereas the even coefficient shifts
$K_{n,M}$. For bounded Lipschitz projections $m_h,g_h$, the triangular
weights give
\begin{equation*}
 \frac nM\kappa^o_{n,M}(h)\to\frac32\{m_h(1)-m_h(0)\},
 \qquad
 \frac nM\kappa^e_{n,M}(h)\to-3\{g_h(0)+g_h(1)\}.
\end{equation*}
For unbounded scores, the exact expressions in
\eqref{up:eq:boundary-coefficients} remain valid, but the behaviour
of the scores near the endpoints may alter the asymptotic orders
of the boundary coefficients.

\begin{theorem}[Mean expansion and local asymptotic distribution]
\label{up:thm:local}
Suppose \eqref{up:eq:path-expansion}--\eqref{up:eq:path-variation} hold,
$\theta_n\to0$, $M\to\infty$ and $M=o(n)$. Then
\begin{align*}
 \E_{\theta_n}\xi^\pm_{n,M}
 &=\theta_n\{\kappa^e_{n,M}(h)\pm\kappa^o_{n,M}(h)\}
       +c_h\theta_n^2+o(\theta_n^2),\\
 \var_{\theta_n}(\xi^\pm_{n,M})
 &\le C\{\sig^2+\theta_n^2/n\}.
\end{align*}
Let $\mu_n^\pm=\E_{\theta_n}\xi^\pm_{n,M}$. If
\begin{equation*}
 \frac{\theta_n^2}{n\sig^2}\to0,
\end{equation*}
then $(\xi^\pm_{n,M}-\mu_n^\pm)/\sig\dto N(0,1)$
and $\var_{\theta_n}(\xi^\pm_{n,M})/\sig^2\to1$.
If also $M^2/n\to\lambda\in[0,\infty]$, then
\begin{equation*}
 \sig^{-1}
 \begin{pmatrix}\xi^+_{n,M}-\mu_n^+\\\xi^-_{n,M}-\mu_n^-\end{pmatrix}
 \dto N_2\left\{0,
       \begin{pmatrix}1&r_\lambda\\r_\lambda&1\end{pmatrix}\right\},
\end{equation*}
where $r_\lambda$ is defined in \eqref{eq:jointnull}.
\end{theorem}

\subsection{Detection boundary and local power}
\label{up:sec:power}

For $a\in\mathbb R$, $b\ge0$ and $0\le w\le1$, define
\begin{equation}
 \pi_\alpha(a,b,w)
 =1-\int_{-\infty}^{\infty}\phi(z)
 \Phi\!\left\{
 \frac{c_\alpha(w)-a-|\sqrt{15w/16}\,z+b|}
      {\sqrt{1-15w/16}}\right\}\,dz,
 \label{eq:localpower}
\end{equation}
where $c_\alpha(w)$ is the null quantile from Section~\ref{sec:null}.

\begin{theorem}[Detection boundary and local power]
\label{up:thm:power}
Suppose \eqref{up:eq:path-expansion}--\eqref{up:eq:path-variation} hold,
$\theta_n\to0$, $M\to\infty$ and $M=o(n)$. For every fixed
$\alpha\in(0,1)$, the analytic test \eqref{eq:calibration} and the
permutation test \eqref{eq:test} with $B_n\to\infty$ satisfy the
following assertions.
\begin{enumerate}
\item[(i)] If $\theta_n^2=O(\sig)$ and
\begin{equation*}
 \frac{\theta_n\kappa^e_{n,M}(h)+c_h\theta_n^2}{\sig}\to a,
 \qquad
 \frac{|\theta_n\kappa^o_{n,M}(h)|}{\sig}\to b,
 \qquad
 \frac{4M^2}{3n+4M^2}\to w,
\end{equation*}
their powers tend to $\pi_\alpha(a,b,w)$. Here, $a$ may be negative.
If
\[
 \frac{\theta_n^2+|\theta_n|
       \{|\kappa^e_{n,M}(h)|+|\kappa^o_{n,M}(h)|\}}{\sig}\to0,
\]
both powers tend to $\alpha$, without a limit assumption on $M^2/n$.

\item[(ii)] Suppose additionally that
$\theta_n\kappa^e_{n,M}(h)\ge0$ eventually. A detection boundary is
\begin{equation*}
 r_{n,M}(h)=\min\left\{\sig^{1/2},
       \frac{\sig}{|\kappa^e_{n,M}(h)|+|\kappa^o_{n,M}(h)|}\right\},
\end{equation*}
where division by zero gives infinity. The powers tend to one if
$|\theta_n|/r_{n,M}(h)\to\infty$, and to $\alpha$ if this ratio tends
to zero. If the ratio tends to $t\in(0,\infty)$, each power sequence
has lower and upper limits strictly between $\alpha$ and one.

\end{enumerate}
\end{theorem}

Under the conditions of Theorem~\ref{up:thm:power}(i), the limiting statistic is
\begin{equation*}
 \frac{T_{n,M}}{\sig}\dto
 a+\sqrt{1-15w/16}\,Z_0+
       |\sqrt{15w/16}\,Z_1+b|,
\end{equation*}
where $Z_0,Z_1$ are independent standard normals. The common shift
combines the even boundary drift and the positive quadratic signal;
the odd boundary drift appears inside the absolute value. If $a,b\ge0$
and $a+b>0$, then $\alpha<\pi_\alpha(a,b,w)<1$.
A negative common drift can reduce power, explaining the sign condition
in part~(ii). For instance, as Example~4 below shows, the power can even tend to zero.

\subsection{Concrete  examples}
\label{up:sec:examples}

We first revisit the detection boundary conjecture of
\citet{LinHan2023} under Gaussian alternatives.

\paragraph{Example 1: Gaussian copulas and the detection boundary conjecture.}
For a Gaussian copula with correlation $\theta=\rho$,
\[
 h(u,v)=\Phi^{-1}(u)\Phi^{-1}(v),\qquad
 m_h(u)=\frac{\Phi^{-1}(u)}{2\sqrt\pi},\qquad
 g_h=0,\qquad c_h=\frac{\sqrt3}{\pi}.
\]
Let $Z_{(1)}<\cdots<Z_{(n)}$ be standard normal order statistics. Then
$\kappa^e_{n,M}(h)=0$ and $\kappa^o_{n,M}(h)=\kap$, where
\begin{equation}
 \kap=
 \frac{3n\sum_{j=1}^M(M-j+1)\E\{Z_{(n-j+1)}\}}
 {\sqrt\pi(n+1)\{nM+M(M+1)/4\}}.
 \label{eq:driftcoefficient}
\end{equation}
The Gaussian tail yields
\begin{equation*}
 \kap\sim\frac3{\sqrt{2\pi}}\frac Mn\{\log(n/M)\}^{1/2},
 \qquad M\to\infty,\quad M=o(n),
\end{equation*}
and Theorem~\ref{up:thm:local} gives
\begin{equation*}
 \E_{\rho_n}\xi^\pm_{n,M}
 =\pm\kap\rho_n+\frac{\sqrt3}{\pi}\rho_n^2+o(\rho_n^2).
\end{equation*}

For the Gaussian local-power analysis in \citet{LinHan2023}, they  considered
\begin{equation}
 M/\log n\to\infty,\qquad M(\log n)^{3/2}/n\to0,
 \label{eq:admissible}
\end{equation}
and proposed the boundary
\begin{equation*}
 \zeta_{n,M}
 =(n^{1/2}M^{-3/2}\vee M^{-1/2})
       \wedge\{(nM)^{-1/4}\vee n^{-1/2}M^{1/4}\}.
\end{equation*}
They proved consistency above this rate and nonconsistency below it
for sufficiently small fixed significance levels when $M=o(n^{1/4})$.
Their Remark~15 conjectures the latter conclusion throughout
\eqref{eq:admissible}. However, the boundary obtained from
Theorem~\ref{up:thm:power} has order
\begin{equation}
 \rate=
 \frac{n^{1/2}M^{-3/2}\vee M^{-1/2}}{\{\log(n/M)\}^{1/2}}
       \wedge\{(nM)^{-1/4}\vee n^{-1/2}M^{1/4}\}
 \asymp\min\{\sig^{1/2},\sig/\kap\}.
 \label{eq:correctedboundary}
\end{equation}
Hence, the linear-signal part of the proposed boundary requires a
square-root logarithmic correction. The corrected boundary and its
local-power formula hold throughout $M\to\infty$, $M=o(n)$, as stated in the following corollary.

\begin{corollary}\label{cor:counterexample}
For fixed $2/3\le\gamma<1$, let
\[
 M=\lfloor n^\gamma\rfloor,\qquad
 \rho_n=M^{-1/2}\{\log(n/M)\}^{-1/4}.
\]
Then $\rho_n/\zeta_{n,M}\to0$, and the power  of their test tends to
one at every fixed $\alpha\in(0,1)$, with $B_n\to\infty$.
\end{corollary}

For fixed $0<\gamma<1$ and $M=\lfloor n^\gamma\rfloor$,
\begin{equation*}
 \rate\asymp
 \begin{cases}
 (nM)^{-1/4},&0<\gamma\le1/2,\\
 n^{-1/2}M^{1/4},&1/2<\gamma<2/3,\\
 \{M\log(n/M)\}^{-1/2},&2/3\le\gamma<1.
 \end{cases}
\end{equation*}
The polynomial exponents in the original conjecture are unchanged.
The detection boundary first decreases, then increases, and finally
decreases as the neighbourhood size grows. The logarithmic factor shifts the second transition from
neighbourhoods of order $n^{2/3}$ to those of order
$n^{2/3}/(\log n)^{2/3}$.

We next consider local alternatives beyond the Gaussian model and show
that the detection boundary can vary substantially with the
underlying dependence structure.
\paragraph{Example 2: Farlie--Gumbel--Morgenstern copulas.}
Take $h(u,v)=(1-2u)(1-2v)$, so that
$C_\theta(u,v)=uv+\theta uv(1-u)(1-v)$ for $|\theta|\le1$.
The population coefficient is $\xi(C_\theta)=\theta^2/15$
\citep{AnsariRockel2024}. Here, $\kappa^e_{n,M}(h)=0$, $c_h=1/15$, and
\begin{equation*}
 \kappa^o_{n,M}(h)
 =\frac{nM(M+1)}{2(n+1)\{nM+M(M+1)/4\}}
   \left\{1-\frac{2(M+2)}{3(n+1)}\right\}
 \sim\frac M{2n}.
\end{equation*}
The detection boundary therefore has order
\begin{equation*}
 \{n^{1/2}M^{-3/2}\vee M^{-1/2}\}
       \wedge\{(nM)^{-1/4}\vee n^{-1/2}M^{1/4}\}
 =\zeta_{n,M}.
\end{equation*}
Interestingly, the detection boundary for the FGM family
coincides in order with the rate conjectured by
\citet{LinHan2023} for Gaussian alternatives.

\paragraph{Example 3: a cosine score with no linear boundary signal.}
Let
\[
 c_\theta(u,v)=1+\theta\cos(2\pi u)(1-2v),\qquad |\theta|\le1.
\]
Here $g_h=0$, while $m_h(u)=-\cos(2\pi u)/6$ is even about $1/2$.
Since $v_{n+1-i}=-v_i$, symmetry of uniform order statistics gives
$\kappa^e_{n,M}(h)=\kappa^o_{n,M}(h)=0$ exactly. Also $c_h=1/10$,
so the detection boundary has order
\begin{equation*}
 (nM)^{-1/4}\vee n^{-1/2}M^{1/4}.
\end{equation*}
It is minimized at $M\asymp n^{1/2}$, with order $n^{-3/8}$.
At $\theta_n=t\sig^{1/2}$ and $4M^2/(3n+4M^2)\to w$, the limiting
power is $\pi_\alpha(t^2/10,0,w)$. For a bounded rank-one score $h(u,v)=a(u)(1-2v)$,
the population coefficient is
$\xi(C_\theta)=\theta^2\|a\|_2^2/5$.
By rescaling the covariate scores to have the same $L^2$ norm,
the FGM and cosine copulas can have identical population
Chatterjee correlations but different detection boundaries.
This highlights the role of boundary effects beyond the
strength of dependence measured by the population coefficient.

\paragraph{Example 4: A cosine score with an adverse common drift.}
Consider
\[
 c_\theta(u,v)=1-\theta\cos(2\pi u)\cos(2\pi v),
 \qquad 0\le\theta\le1.
\]
This score is even in the response. Its projections satisfy
  $m_h=0$, $g_h(u)=\cos(2\pi u)/(4\pi^2)$,
$c_h=3/(8\pi^2)$, $\kappa^o_{n,M}(h)=0$, and
$\kappa^e_{n,M}(h)\sim-3M/(2\pi^2n)$.
If
\begin{equation}
 n^{2/3}=o(M),\qquad M=o(n),\qquad
 M^{-1/2}=o(\theta_n),\qquad \theta_n=o(M/n),
 \label{cop:eq:adverse-range}
\end{equation}
both means are asymptotic to $-3M\theta_n/(2\pi^2n)$.
The variance bound in Theorem~\ref{up:thm:local} gives
$T_{n,M}/\sig\to-\infty$ in probability, and the test has power
tending to zero at every fixed $\alpha\in(0,1)$. For example,
\eqref{cop:eq:adverse-range} holds for $M=\lfloor n^\gamma\rfloor$,
$2/3<\gamma<1$, and $\theta_n=n^{-1/2}M^{1/4}$.
Despite the strictly positive population coefficient
$3\theta_n^2/(8\pi^2)$, the power tends to zero because
response reflection does not eliminate the negative common drift.
This interesting example illustrates the necessity of the sign condition in
Theorem~\ref{up:thm:power}(ii) and motivates the use of regular
comparison graphs in Section~\ref{gr:sec:graphs}.

\subsection{Additional results under Student-\texorpdfstring{$t$}{t} copulas}
\label{cop:sec:student}

Recently, \citet{Fuchs2026} studied the population Chatterjee
correlation under Student-$t$ copula dependence and developed
a semiparametric estimation theory. However, the detection
boundary and local power of the boosted rank test under
Student-$t$ alternatives were not addressed.
We investigate these questions by allowing both the correlation
parameter and the degrees of freedom to vary with the sample size.

Let $C_{\rho,\eta}$ be the copula of a centred bivariate Student-$t$
distribution with scatter correlation $\rho$ and degrees of freedom
$\nu=1/\eta$; $\eta=0$ denotes the Gaussian limit. At finite $\nu$,
$\rho=0$ does not give independence, since the two coordinates share
a random scale. Therefore, we need to approach independence through
$(\rho_n,\eta_n)\to(0,0)$, with $\eta_n\ge0$.

Alongside \eqref{eq:driftcoefficient}, define
\begin{equation*}
 \kappa^{(t)}_{n,M}
 =\frac{\sqrt3\,n\sum_{j=1}^M(M-j+1)
                   \E\{Z_{(n-j+1)}^2-1\}}
 {2\pi(n+1)\{nM+M(M+1)/4\}},
\end{equation*}
using the same normal order statistics. Both coefficients are positive
eventually, and
\begin{equation*}
 \kappa^{(t)}_{n,M}\sim
 \frac{\sqrt3}{2\pi}\frac Mn\log(n/M),
 \qquad M\to\infty,\quad M=o(n).
\end{equation*}
The relevant signal is
\begin{equation*}
 \mathcal S_{n,M}(\rho,\eta)
 =\kap|\rho|+\kappa^{(t)}_{n,M}\eta
       +\frac{\sqrt3}{\pi}\rho^2
       +\frac{1}{2\pi\sqrt3}\eta^2.
\end{equation*}

\begin{theorem}[Two-parameter detection boundary]
\label{cop:thm:student-power}
\label{cop:thm:student}
Suppose the observations have copula $C_{\rho_n,\eta_n}$, where
$(\rho_n,\eta_n)\to(0,0)$ and $\eta_n\ge0$. Let $M\to\infty$,
$M=o(n)$ and $B_n\to\infty$. For every fixed $\alpha\in(0,1)$,
the simulation test \eqref{eq:test} and analytic test
\eqref{eq:calibration} have power tending to one if
$\mathcal S_{n,M}(\rho_n,\eta_n)/\sig\to\infty$, and to $\alpha$
if this ratio tends to zero. If
\[
 0<\liminf_n\frac{\mathcal S_{n,M}(\rho_n,\eta_n)}{\sig}
 \le\limsup_n\frac{\mathcal S_{n,M}(\rho_n,\eta_n)}{\sig}<\infty,
\]
each power sequence has lower and upper limits strictly between
$\alpha$ and one. More precisely, if
$\mathcal S_{n,M}(\rho_n,\eta_n)=O(\sig)$ and
\begin{equation*}
 \begin{gathered}
 \frac{\kappa^{(t)}_{n,M}\eta_n+
        (\sqrt3/\pi)\rho_n^2+(2\pi\sqrt3)^{-1}\eta_n^2}{\sig}\to a,\\
 \frac{\kap|\rho_n|}{\sig}\to b,
 \qquad \frac{4M^2}{3n+4M^2}\to w,
 \end{gathered}
\end{equation*}
the power  tends to $\pi_\alpha(a,b,w)$ in \eqref{eq:localpower}.
\end{theorem}

The detection boundary in the two-dimensional parameter space
is characterised by $\mathcal S_{n,M}(\rho,\eta)\asymp\sig$.
When dependence arises solely through the correlation parameter
($\eta=0$), the detection boundary reduces to the Gaussian
rate in \eqref{eq:correctedboundary}. When dependence arises only from the shared random scale
($\rho=0$), the detection boundary for $\eta=1/\nu$ is given by
\begin{equation*}
 r^{(t)}_{n,M}
 =\frac{n^{1/2}M^{-3/2}\vee M^{-1/2}}{\log(n/M)}
       \wedge\{(nM)^{-1/4}\vee n^{-1/2}M^{1/4}\}
 \asymp\min\{\sig^{1/2},\sig/\kappa^{(t)}_{n,M}\}.
\end{equation*}
Thus, power tends to $\alpha$ when both $|\rho_n|/\rate$ and
$\eta_n/r^{(t)}_{n,M}$ tend to zero, and to one when their maximum
diverges. The mean expansion underlying the result is
\begin{equation*}
 \E_{\rho_n,\eta_n}\xi^\pm_{n,M}
 =\pm\kap\rho_n+\kappa^{(t)}_{n,M}\eta_n
       +\frac{\sqrt3}{\pi}\rho_n^2
       +\frac1{2\pi\sqrt3}\eta_n^2
       +o(\rho_n^2+\eta_n^2).
\end{equation*}
The different logarithmic gains can be traced to the two
copula scores
$\Phi^{-1}(u)\Phi^{-1}(v)$ and
$\{[\Phi^{-1}(u)]^2-1\}\{[\Phi^{-1}(v)]^2-1\}/2$.
Their covariate factors grow linearly and quadratically in
the normal quantile, respectively, leading to a stronger
tail amplification in the scale direction.

\section{A new rank test  on regular graphs}
\label{gr:sec:graphs}

Our findings in the preceding sections reveal that boundary effects
can substantially affect the detection ability of boosted Chatterjee
rank tests. This motivates us to consider regular comparison
graphs, in which each observation participates in the same number
of comparisons. Specifically, we study a regular-graph specialisation
of the graph-based rank measures of \citet{DebGhosalSen2020} with
kernel $K(v,w)=2\min(v,w)$. The resulting statistic also admits
a rank-distance representation related to the work of
\citet{Zhang2026}.

\subsection{Asymptotic null distribution}
\label{gr:sec:null}

Let $\mathcal G_n=(\{1,\ldots,n\},E_n)$ be a deterministic simple
undirected $d_n$-regular graph on the ordered covariate positions,
where $1\le d_n\le n-1$ and $e_n=|E_n|=nd_n/2$. Define
\begin{equation}
 \widehat\xi_{\mathcal G_n}
 =1-\frac{3}{(n+1)e_n}\sum_{\{i,j\}\in E_n}|R_i-R_j|.
 \label{gr:eq:statistic}
\end{equation}
Each edge is counted once. Regularity gives
$\sum_{\{i,j\}\in E_n}(R_i+R_j)=e_n(n+1)$, so equivalently
\[
 \widehat\xi_{\mathcal G_n}
 =-2+\frac{6}{(n+1)e_n}\sum_{\{i,j\}\in E_n}\min(R_i,R_j).
\]
This statistic is unchanged by response reflection. It is also noted that the following result
requires no connectivity or any locality condition on the graph.

\begin{theorem}[Exact null moments and Gaussian limits]
\label{gr:thm:null}
Suppose that $X$ and $Y$ are independent and have continuous margins.
\begin{enumerate}
\item[(i)] For $n\ge4$,
\begin{equation*}
 \E_0\widehat\xi_{\mathcal G_n}=0,
 \qquad
 s_{\mathcal G_n}^2:=\var_0(\widehat\xi_{\mathcal G_n})
 =\frac{4(n-1-d_n)}{5nd_n(n+1)}.
\end{equation*}
If $\mathcal H_n$ is any other deterministic nonempty simple regular
graph on the same vertices, with $f_n$ edges, then the two statistics satisfy
\begin{equation}
 \Cov_0(\widehat\xi_{\mathcal G_n},\widehat\xi_{\mathcal H_n})
 =\frac{2(n-1)}{5(n+1)}
 \left\{\frac{|E_n\cap E(\mathcal H_n)|}{e_nf_n}
                  -\frac{2}{n(n-1)}\right\}.
 \label{gr:eq:nullcov}
\end{equation}
\item[(ii)] If $1\le d_n=o(n)$, then
\begin{equation}
 \frac{\widehat\xi_{\mathcal G_n}}{s_{\mathcal G_n}}
 \dto N(0,1),
 \qquad
 \sqrt{nd_n}\,\widehat\xi_{\mathcal G_n}\dto N(0,4/5).
 \label{gr:eq:nullclt}
\end{equation}
\item[(iii)] Let $p$ be fixed and let
$\mathcal G_{1,n},\ldots,\mathcal G_{p,n}$ be such graphs with
$1\le d_{\ell,n}=o(n)$ for every $\ell$. If their exact null
correlation matrices $\Sigma_n$ converge to $\Sigma$, then
\begin{equation*}
 \left(\frac{\widehat\xi_{\mathcal G_{\ell,n}}}
                  {s_{\mathcal G_{\ell,n}}}\right)_{\ell=1}^p
 \dto N_p(0,\Sigma).
\end{equation*}
Here, the matrix $\Sigma$ may be singular.
\end{enumerate}
\end{theorem}

The exact covariance formula in \eqref{gr:eq:nullcov} reveals how the dependence between
two graph-based statistics is determined by the overlap of their
comparison edges, with a correction for sampling ranks without
replacement. At the extreme of a complete graph ($d_n=n-1$),
the statistic becomes identically zero and hence loses
all ability to detect dependence.

The key to establishing the Gaussian
limits in \eqref{gr:eq:nullclt} is that degree regularity eliminates the linear Hoeffding
projection exactly, allowing us to apply a martingale central
limit theorem to the remaining canonical quadratic graph sum.
Notably, our central limit theorem holds throughout the range
$1\leq d_n=o(n)$, including bounded degrees. When $d_n\to\infty$,
the variance of the statistic at the $n^{1/2}$ scale vanishes
at rate $d_n^{-1}$, a setting not covered by the positive-variance
condition in \citet[Theorem~8.2]{DebGhosalSen2020}.

\subsection{Consistency and local power}
\label{gr:sec:local}

A natural question is whether the regular-graph statistic
in \eqref{gr:eq:statistic} retains the population interpretation of
Chatterjee's rank correlation. For a distribution with continuous
margins and copula $C$, write $U=F_X(X)$ and $V=F_Y(Y)$. The
population coefficient of \citet{Chatterjee2021} is then
\(
 \xi(C)=6\int_0^1\var\{\prb(V\le v\mid U)\}\,dv.
\)
To answer this question, consider the average-edge locality condition
\normalcolor
\begin{equation}
 \frac1{e_n}\sum_{\{i,j\}\in E_n}\frac{|i-j|}{n}\to 0.
 \label{gr:eq:locality}
\end{equation}
This condition permits a vanishing fraction of long comparisons.
The following proposition shows that it is both necessary and
sufficient for universal consistency.

\begin{proposition}[Universal consistency]
\label{gr:prop:consistency}
For each $n\ge2$, let $\mathcal G_n$ be a deterministic simple
undirected $d_n$-regular graph on the ordered covariate positions,
with $d_n\ge1$.
The following statements are equivalent.
\begin{enumerate}
\item[(i)] Condition~\eqref{gr:eq:locality} holds.
\item[(ii)] For every joint law with continuous margins and
copula $C$, $\widehat\xi_{\mathcal G_n}\to\xi(C)$ almost surely.
\item[(iii)] For every joint law with continuous margins and
copula $C$, $\widehat\xi_{\mathcal G_n}\to\xi(C)$
in probability.
\end{enumerate}
\end{proposition}
Here,  the degree may remain bounded,
the graph may be disconnected and the copula need not have a density.

Under \eqref{gr:eq:locality}, the limit $\xi(C)$ is positive for
every fixed alternative. For local alternatives, we ask how rapidly
$\xi(C_\theta)$ can tend to zero as $\theta\to0$ while dependence
remains detectable.
\normalcolor
Recall the
conditional-variation condition \eqref{up:eq:path-variation}, including
its absolute-continuity and local boundedness requirements, but replace
\eqref{up:eq:path-expansion} by the following weaker condition
\begin{equation}
 h_\theta:=\frac{c_\theta-1}{\theta}\to  h
 \quad\hbox{in }L^3((0,1)^2),\qquad h\ne0.
 \label{gr:eq:path-differentiability}
\end{equation}
Here $c_0=1$, and $H_h$ and $c_h=6\|H_h\|_2^2>0$ are defined as
above. This relaxation is made possible by degree regularity, which
eliminates the linear term in the mean expansion exactly, so
that first-order differentiability of the copula density suffices.

For $1\le d_n=o(n)$ and a fixed $\alpha\in(0,1)$, the normal
test rejects when
\begin{equation}
 \widehat\xi_{\mathcal G_n}>s_{\mathcal G_n}z_{1-\alpha},
 \qquad z_{1-\alpha}=\Phi^{-1}(1-\alpha).
 \label{gr:eq:test}
\end{equation}
Alternatively, the test can also be calibrated by permutation, as in
\eqref{eq:test}, with $T_{n,M}$ replaced by
$\widehat\xi_{\mathcal G_n}$ and the response ranks independently
permuted while keeping the comparison graph fixed.

\begin{theorem}[Local power on regular comparison graphs]
\label{gr:thm:local}
Suppose $1\le d_n=o(n)$, \eqref{gr:eq:locality} holds, and the copula
path satisfies \eqref{gr:eq:path-differentiability} and
\eqref{up:eq:path-variation}. For $\theta_n\to0$,
\begin{align*}
 \E_{\theta_n}\widehat\xi_{\mathcal G_n}
 &=c_h\theta_n^2+o(\theta_n^2),\\
 \var_{\theta_n}(\widehat\xi_{\mathcal G_n})
 &\le C\{(nd_n)^{-1}+\theta_n^2/n\}.
\end{align*}
If also $d_n\theta_n^2\to0$, then
\begin{equation*}
 \frac{\widehat\xi_{\mathcal G_n}
     -\E_{\theta_n}\widehat\xi_{\mathcal G_n}}{s_{\mathcal G_n}}
 \dto N(0,1),
 \qquad
 \frac{\var_{\theta_n}(\widehat\xi_{\mathcal G_n})}
      {s_{\mathcal G_n}^2}\to 1.
\end{equation*}
A detection boundary is
\begin{equation*}
 r_{n,d_n}^{\rm reg}=(nd_n)^{-1/4}.
\end{equation*}
Both \eqref{gr:eq:test} and the permutation test with $B_n\to\infty$
have power tending to $\alpha$ if $|\theta_n|/r_{n,d_n}^{\rm reg}\to0$,
and to one if this ratio diverges. If it tends to $t\in(0,\infty)$,
their limiting power is
\begin{equation*}
 1-\Phi\left(z_{1-\alpha}-\frac{\sqrt5}{2}c_ht^2\right).
\end{equation*}
\end{theorem}

Theorem~\ref{gr:thm:local} applies to any deterministic simple $d_n$-regular
comparison graph satisfying the locality condition
\eqref{gr:eq:locality}, regardless of its specific construction.
Since degree regularity eliminates the linear term in the conditional
mean expansion for every copula direction,
first-order differentiability in $L^3$ suffices, and no sign
condition on the boundary drift is needed.
At the detection boundary, the additional condition for
asymptotic normality is automatically satisfied, since
$d_n\theta_n^2=O\{(d_n/n)^{1/2}\}\to0$.
All four single-parameter copula families in Section \ref{up:sec:examples}
are covered by this theorem, with the same quadratic signal
coefficients $c_h$ as previously derived.

\subsection{A regular graph of minimum bandwidth}
\label{gr:sec:examples}

At a given degree, all regular graphs have the same null variance,
but the choice of edges affects how much of the dependence signal
is retained.
Here, we exploit the ordering of the covariates and consider two
criteria for graph locality: the bandwidth and the normalised
moments of comparison distance, defined respectively as
\begin{equation*}
 B(\mathcal G)=\max_{\{i,j\}\in E(\mathcal G)}|i-j|,
 \qquad
 L_p(\mathcal G)=\frac{1}{|E(\mathcal G)|}
 \sum_{\{i,j\}\in E(\mathcal G)}\left(\frac{|i-j|}{n}\right)^p,
 \qquad p>0.
\end{equation*}
In particular, \eqref{gr:eq:locality} requires $L_1(\mathcal G_n)\to0$.
The construction of local regular graphs is related
to the $b$-matching approach of \citet{JebaraWangChang2009},
which minimises the total edge cost (similar to our proposed comparison distance) subject to degree constraints.

Let $\mathfrak G_{n,2M}$ denote the class of simple $2M$-regular
graphs on $\{1,\ldots,n\}$. Since vertex 1 must have $2M$ distinct
neighbours, we necessarily have $B(\mathcal G)\ge 2M$ for every
$\mathcal G\in\mathfrak G_{n,2M}$. Our objective is to attain
this lower bound while preserving as many of the original
nearest-neighbour comparisons as possible. To this end, we
construct a regular graph by modifying only $O(M^2)$ edges
of the band graph with $1\le |i-j|\le M$.

Suppose $M\ge3$, $M\equiv0$ or $3\pmod4$ and $n\ge6M+2$.
In the band graph, all interior vertices have degree $2M$,
whereas vertices near the two boundaries have smaller degrees.
We first describe how to restore degree regularity at the
left boundary; the right boundary is treated symmetrically.
For each vertex $i=1,\ldots,M$, there are $M+1-i$ missing
neighbours. A natural way to fill this deficit is to connect
vertex $i$ to its nearest vertices not already connected to it,
namely $t_i,\ldots,t_M$, where
\(
 t_j=M+1+j,\,\, 1\le j\le M.
\)
Although these additions restore the degrees of the boundary
vertices, they create an excess degree of $j$ at vertex $t_j$.
To remove these excess degrees, consider deleting the existing
edges $\{t_i,t_j\}$ for $i<j$ and $i+j\ge M+1$.
This would eliminate all excess degrees except for one at
each vertex $t_j$ with $2j\ge M+1$, because self-loops are
not allowed.

To eliminate the remaining excess degrees, we introduce an
auxiliary vertex $w=2M+2$. The parity restriction on $M$
ensures that the number of affected vertices,
$\lceil M/2\rceil$, is even. Let $\ell=\lceil M/2\rceil/2$
and partition their indices into two equally sized sets,
\[
 H_-=\{M-2\ell+1,\ldots,M-\ell\},\qquad
 H_+=\{M-\ell+1,\ldots,M\}.
\]
The idea is to redirect one added edge from each vertex
indexed by $H_+$ to $w$, and to delete one edge connecting
each vertex indexed by $H_-$ to $w$. In this way, the remaining
excess degrees are eliminated without changing the degree of $w$.

Specifically, starting from the original band graph, we perform
the following two operations:
\begin{enumerate}
\item[(i)] Add the edges $\{i,t_j\}$ for $1\le i\le j\le M$,
except that $\{j,t_j\}$ is replaced by $\{j,w\}$ for each
$j\in H_+$.
\item[(ii)] Delete the edges $\{t_i,t_j\}$ for
$1\le i<j\le M$ with $i+j\ge M+1$, together with
$\{t_j,w\}$ for each $j\in H_-$.
\end{enumerate}
Apply the same operations at the right boundary by reflecting
the vertex indices through $i\mapsto n+1-i$.
Denote the resulting graph by $\Gnew$ and the test based on
$\widehat\xi_{\Gnew}$ in \eqref{gr:eq:statistic} by NEW.
In practice, any target neighbourhood size $M\ge3$ can be
rounded down by at most two to satisfy the parity restriction.
\begin{theorem}[Minimum bandwidth and optimal locality]
\label{gr:thm:optimal-locality}
Under the conditions of the construction, $\Gnew$ is simple and
$2M$-regular, has $nM$ edges and satisfies
\begin{equation*}
 B(\Gnew)=\min_{\mathcal G\in\mathfrak G_{n,2M}}B(\mathcal G)=2M.
\end{equation*}
For every $p>0$, every integer $M\ge1$ with $2M<n$ and every
$\mathcal G\in\mathfrak G_{n,2M}$,
\begin{equation*}
 L_p(\mathcal G)
 \ge \frac1M\sum_{m=1}^M\left(\frac mn\right)^p.
\end{equation*}
For the admissible $(n,M)$ above,
\begin{equation*}
 1\le
 \frac{L_p(\Gnew)}
      {\displaystyle\inf_{\mathcal G\in\mathfrak G_{n,2M}} L_p(\mathcal G)}
 \le 1+\frac{2^p(p+1)(M+1)}{n}.
\end{equation*}
Thus, for each fixed $p>0$, the ratio tends to one if $M=o(n)$.
If also $M\to\infty$, then
\begin{equation*}
 L_p(\Gnew)
 \sim \inf_{\mathcal G\in\mathfrak G_{n,2M}} L_p(\mathcal G)
 \sim \frac1{p+1}\left(\frac Mn\right)^p.
\end{equation*}
\end{theorem}

\begin{remark}[Statistical interpretation of locality]
\label{gr:rem:locality}
Consider a bounded copula score $h$ with zero marginal integrals and
the path $c_\theta=1+\theta h$. Its conditional distribution function
is $F_{\theta,u}(v)=v+\theta H_h(u,v)$. Suppose that
\(
 \|H_h(u,\cdot)-H_h(u',\cdot)\|_{L^2(0,1)}
       \le L|u-u'|^s\), $u,u'\in[0,1]$, $0<s\le1$.
The use of comparisons between distinct covariate locations
can attenuate the quadratic signal. Under the above
H\"older condition, the component of this signal loss
attributable to the choice of comparison edges is bounded by
$3(n-1)L^2\mathcal D_{n,2s}(\mathcal G_n)/(n+1)$, where
\begin{equation*}
 \mathcal D_{n,p}(\mathcal G_n)
 =\frac1{|E_n|}\sum_{\{i,j\}\in E_n}
       \E|U_{(i)}-U_{(j)}|^p.
\end{equation*}
For each fixed $p>0$, $\mathcal D_{n,p}(\mathcal G_n)\sim
L_p(\mathcal G_n)$ uniformly over $\mathfrak G_{n,2M}$ when
$M\to\infty$; see Lemma~E.1.
Thus, this smoothness-based upper bound is
$3L^2L_{2s}(\mathcal G_n)\{1+o(1)\}$. In the Lipschitz case,
the squared-spacing criterion is
\begin{equation*}
 \mathcal D_{n,2}(\mathcal G_n)
 =\frac1{|E_n|}\sum_{\{i,j\}\in E_n}
   \frac{|i-j|(|i-j|+1)}{(n+1)(n+2)}
 \sim L_2(\mathcal G_n).
\end{equation*}
In the Lipschitz case, the bound is attained by a particular
copula score in the specified class. Consequently, minimising
$\mathcal D_{n,2}(\mathcal G_n)$ is equivalent to minimising
the worst-case quadratic signal loss over this class.
The exact characterisation of this loss is given in
Appendix~E.9.
\end{remark}

\begin{remark}[BRACE as a special case]
\label{gr:rem:brace}
Take $\mathcal G_n$ in \eqref{gr:eq:statistic} to be a union of
cliques on consecutive blocks of equal size $K\ge2$, where $K$ divides
$n$. With $d_n=K-1$ and $e_n=n(K-1)/2$, the statistic reduces to
\[
 1-\frac{6}{n(n+1)(K-1)}
 \sum_{r=1}^{n/K}\ \sum_{\substack{i<j, \,\, i,j\in I_r}} |R_i-R_j|,
 \qquad I_r=\{(r-1)K+1,\ldots,rK\}.
\]
This is exactly the BRACE estimator of \citet{NgouLiLinCai2026}.
For $K=2M+1$, the clique graph $\mathcal G^{\rm cl}_{n,M}$ and
$\Gnew$ have the same bandwidth $2M$ and the same null variance
\begin{equation}
 s_{n,M}^2=\frac{2(n-1-2M)}{5nM(n+1)}.
 \label{gr:eq:cliques}
\end{equation}
However,
their comparison distances have different distributions. In fact,
\begin{equation*}
 L_p(\mathcal G^{\rm cl}_{n,M})
 =\frac1{MK n^p}\sum_{m=1}^{K-1}(K-m)m^p.
\end{equation*}
For each fixed $p>0$, along sequences with $K\mid n$,
$M\to\infty$ and $M=o(n)$,
\begin{equation*}
 \frac{L_p(\mathcal G^{\rm cl}_{n,M})}{L_p(\Gnew)}
 \to \frac{2^{p+1}}{p+2}>1.
\end{equation*}
The ratios tend to $4/3$ for $p=1$ and to $2$ for $p=2$.
Both tests have the same first-order local power under
 Theorem~\ref{gr:thm:local}, but NEW generally achieves higher
finite-sample power, as demonstrated in Section~\ref{sec:numerical}.
\begin{center}
\includegraphics[width=0.8\linewidth]{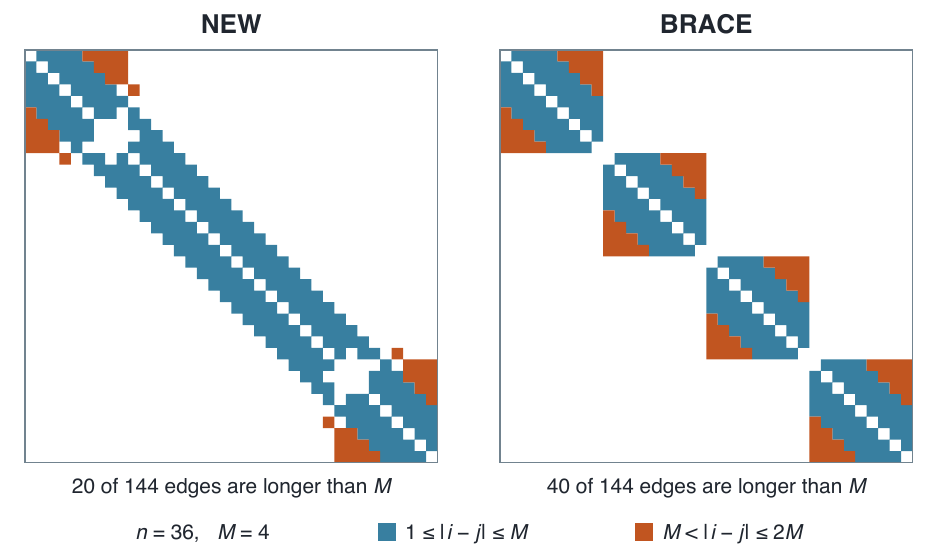}\\[2pt]
\small Adjacency matrices of NEW and BRACE with vertices ordered by $X$.
\end{center}
\end{remark}

The preceding comparison assumes that all cliques have the same
size in BRACE, which may not be feasible for arbitrary sample sizes.
The following corollary extends the comparison to consecutive
cliques of possibly unequal sizes, showing that the locality
advantage of NEW persists when the two graphs have comparable
numbers of edges.

\begin{corollary}[Locality advantage over blockwise clique graphs]
\label{gr:cor:clique}
Suppose $(n,M)$ satisfies the conditions of the construction.
Let $\mathcal C$ be the union of cliques on consecutive blocks of
sizes $K_j$ summing to $n$.
If $\sum_j\binom{K_j}{2}\ge 23nM/24$, then
\[
 L_p(\Gnew)< L_p(\mathcal C),\qquad p=1,2.
\]
If $\sum_j\binom{K_j}{2}\ge nM$ and $M\ge7$, the mean of $g(|i-j|)$ over the edges of
$\Gnew$ is at most the corresponding mean for $\mathcal C$ for
every nondecreasing convex function $g$.
\end{corollary}

\subsection{Detection-boundary comparison}
\label{gr:sec:comparison}

The graph $\Gnew$ has degree $2M$ and satisfies
\eqref{gr:eq:locality} whenever
$M=o(n)$ along the admissible integers, and BRACE with $K=2M+1$ has the
same degree and is local along the divisibility subsequences above.
Both tests therefore have detection boundary of order
\begin{equation}
 r_{n,M}^{\rm reg}=(nM)^{-1/4},\qquad M=o(n).
 \label{gr:eq:regular-rate}
\end{equation}
For the boosted test of \citet{LinHan2023}, the detection
boundaries derived in Section~\ref{sec:local-power} under
Gaussian, FGM and cosine alternatives agree in order with
\eqref{gr:eq:regular-rate} when $M\to\infty$ and
$M=O(n^{1/2})$. When $n^{1/2}=o(M)$ and $M=o(n)$,
the Gaussian detection boundary of the boosted test satisfies
\begin{equation}
 \frac{\rate}{r_{n,M}^{\rm reg}}\to \infty,
 \label{gr:eq:rate-improvement}
\end{equation}
and the corresponding FGM and cosine boundary ratios also diverge.
The improvement comes from removing the boundary contribution to the
null variance while retaining the positive quadratic signal.
Moreover, under \eqref{cop:eq:adverse-range}, the original test
has power tending to zero, whereas NEW and BRACE
test have power tending to one.

\begin{figure}[!ht]
\centering
\includegraphics[width=0.8\linewidth]{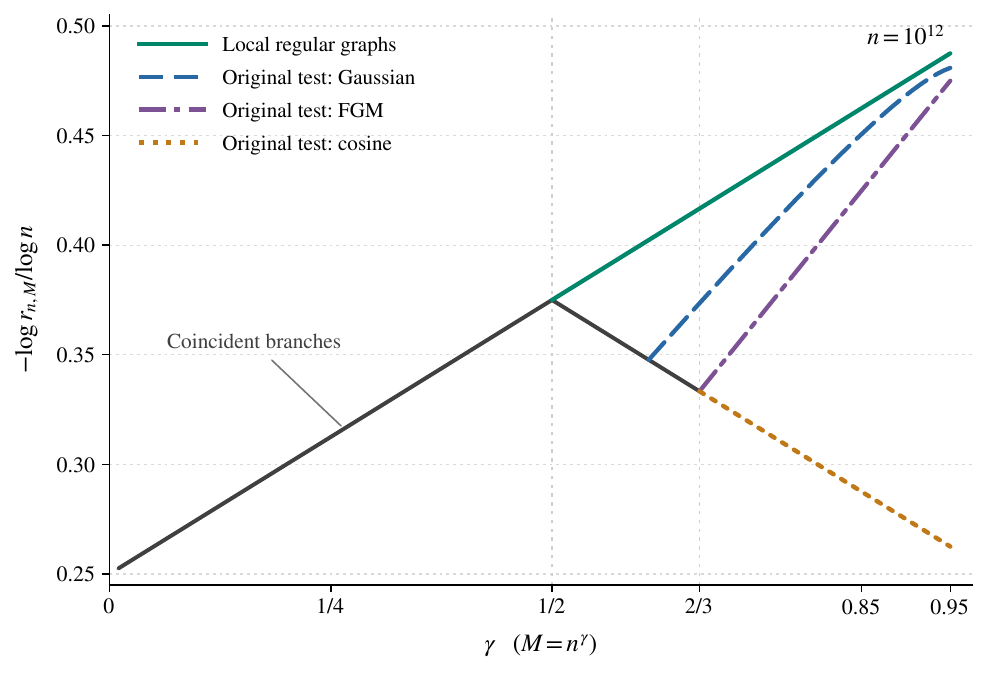}
\caption{Illustration of detection boundaries with $M=n^\gamma$ and $n=10^{12}$.
Coincident portions are shown  in black.
}
\label{fig:copula-boundaries}
\label{fig:boundary}
\end{figure}

Figure~\ref{fig:copula-boundaries} illustrates the detection
boundaries under different copula alternatives. For $M=n^\gamma$,
the detection rate exponent of our regular-graph test is
$(1+\gamma)/4$, which increases monotonically with $\gamma$,
in contrast to the nonmonotone behaviour of the original
boosted test of \citet{LinHan2023}.

\section{Numerical studies}
\label{sec:numerical}

\subsection{Design and calibration}
\label{sim:design}

We compare the test of \citet{LinHan2023} (LH), BRACE
(Remark~\ref{gr:rem:brace}) and NEW (Section~\ref{gr:sec:examples})
under the four copula alternatives of Section~\ref{up:sec:examples}.
We first vary the strength of dependence at fixed $M$ and then vary
$M$ at a fixed population coefficient on the same samples.

Table~\ref{sim:tab:grid} pairs each $M$ near $n^\gamma$ with a block
count $b$. For BRACE the first $n\bmod b$ blocks have size
$\lfloor n/b\rfloor+1$ and the rest have size $\lfloor n/b\rfloor$.
This allows us to retain all observations even when $n$ is not
divisible by the number of blocks. The statistic in
\eqref{gr:eq:statistic} is then normalised by the actual number
of comparisons, $e_n=\sum_j\binom{K_j}{2}$.
Since $|e_n/(nM)-1|\le0.02$, the first conclusion of
Corollary~\ref{gr:cor:clique} applies.

\begin{table}[!htb]
\centering
\caption{Pairs $(M,b)$ of neighbourhood sizes and block counts by target exponent $\gamma$.}
\label{sim:tab:grid}
\smallskip
\small
\begin{tabular*}{\linewidth}{@{\extracolsep{\fill}}lccccccc@{}}
\toprule
$n\backslash\gamma$ & $1/3$ & $2/5$ & $1/2$ & $3/5$ & $2/3$ & $7/10$ & $3/4$\\
\midrule
1000 & $(11,43)$ & $(16,30)$ & $(31,16)$ & $(63,8)$ & $(100,5)$ & $(127,4)$ & $(164,3)$ \\
2000 & $(12,80)$ & $(20,49)$ & $(43,23)$ & $(99,10)$ & $(163,6)$ & $(203,5)$ & $(327,3)$ \\
5000 & $(16,152)$ & $(31,79)$ & $(71,35)$ & $(167,15)$ & $(280,9)$ & $(411,6)$ & $(615,4)$ \\
\bottomrule
\end{tabular*}
\end{table}

All tests are conducted at the nominal significance level of $0.05$,
with rejection probabilities estimated from $5000$ independent
Monte Carlo replications. To ensure a fair comparison, all methods
are applied to the same simulated datasets and, for each sample
size $n$, calibrated using a common set of $100\,000$ independent
uniform rank permutations. Monte Carlo standard errors for paired power differences account
for both calibration and sampling variability, using $2000$
joint resamples of the permutations and analytically evaluated
conditional variances.

\subsection{Power as a function of dependence strength}
\label{sim:signal}

For $\gamma\in\{1/3,1/2,2/3,3/4\}$, choose $\theta\ge0$ so that
\[
 \xi(C_\theta)=a s_{n,M},\qquad a\in\{0,0.5,1,1.5,2,3\},
\]
where $s_{n,M}$ is the null standard deviation of NEW in
\eqref{gr:eq:cliques}. For the Gaussian copula we generate a bivariate normal
sample with correlation $\theta$ and invert $\xi(C_\theta)=(3/\pi)\arcsin\{(1+\theta^2)/2\}-1/2$.
For FGM, cosine and adverse cosine the coefficients are $\theta^2/15$,
$\theta^2/10$ and $3\theta^2/(8\pi^2)$, respectively. We sample the
conditional response by inversion for FGM and cosine and by rejection
sampling for adverse cosine.

\begin{figure}[!htp]
\centering
\includegraphics[width=\linewidth]{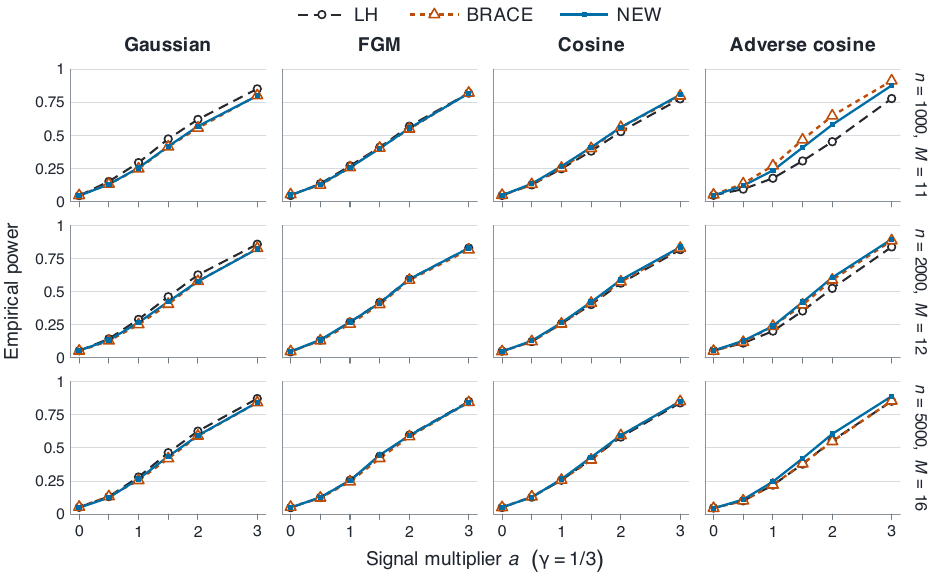}
\caption{Power against the four copula alternatives for $\gamma=1/3$.
The horizontal coordinate is $\xi(C_\theta)/s_{n,M}$. }
\label{sim:fig:13}
\end{figure}

\begin{figure}[!htp]
\centering
\includegraphics[width=\linewidth]{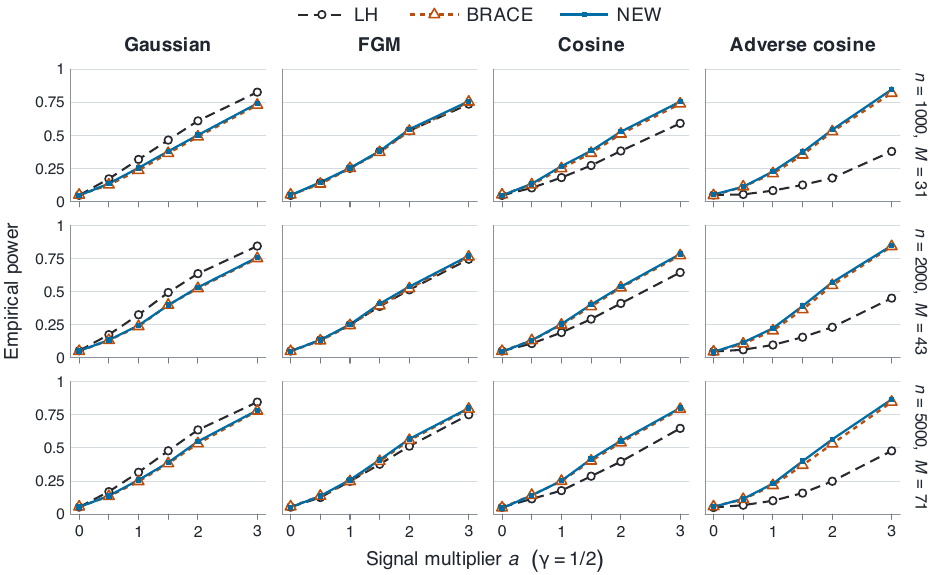}
\caption{Power against the four copula alternatives for $\gamma=1/2$.}
\label{sim:fig:12}
\end{figure}

\begin{figure}[!htp]
\centering
\includegraphics[width=\linewidth]{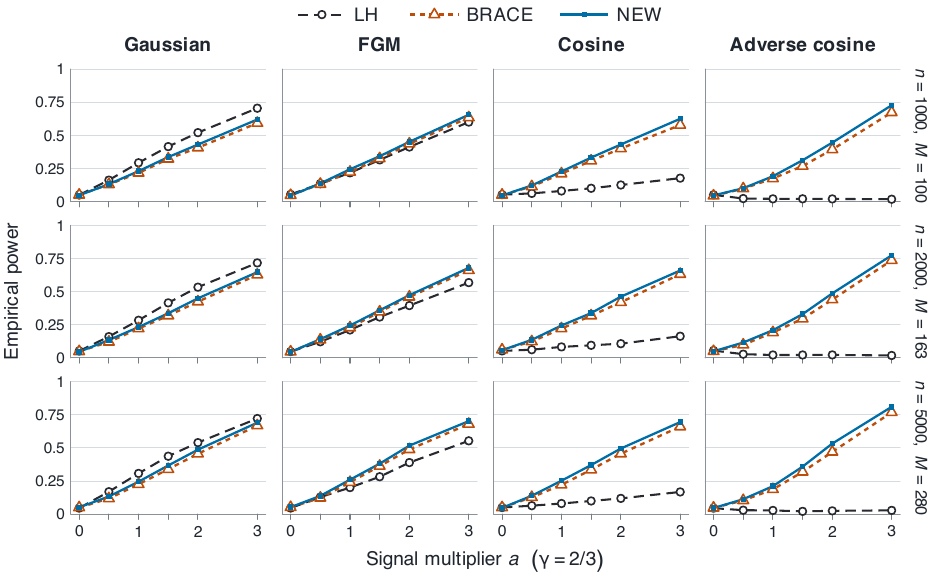}
\caption{Power against the four copula alternatives for $\gamma=2/3$.
 }
\label{sim:fig:23}
\end{figure}

\begin{figure}[!htp]
\centering
\includegraphics[width=\linewidth]{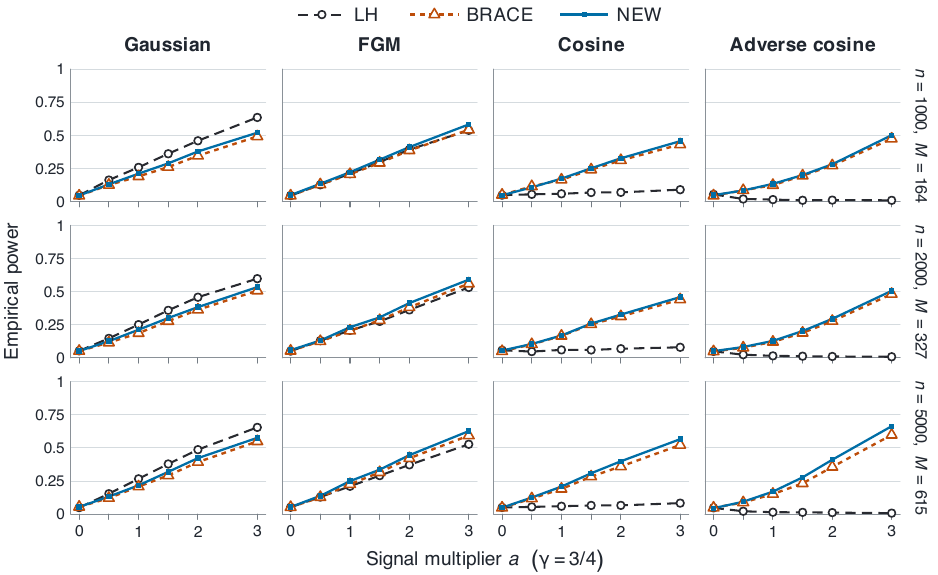}
\caption{Power against the four copula alternatives for $\gamma=3/4$.
 }
\label{sim:fig:34}
\end{figure}

The empirical power curves are presented in
Figures~\ref{sim:fig:13}--\ref{sim:fig:34}.
Under independence, all three tests maintain empirical sizes
close to the nominal significance level. Under the alternatives,
LH exhibits slightly higher power for Gaussian copulas but
generally lower power for non-Gaussian copulas, particularly
for the cosine and adverse cosine alternatives with large $M$.
For the adverse cosine alternative, its power can even fall
below the nominal significance level, in agreement with our
theoretical findings. NEW generally outperforms BRACE across
the simulation settings, with more pronounced gains for larger
neighbourhood sizes.


\subsection{Power at a fixed alternative}
\label{sim:neighbourhood}

\begin{figure}[!ht]
\centering
\includegraphics[width=\linewidth]{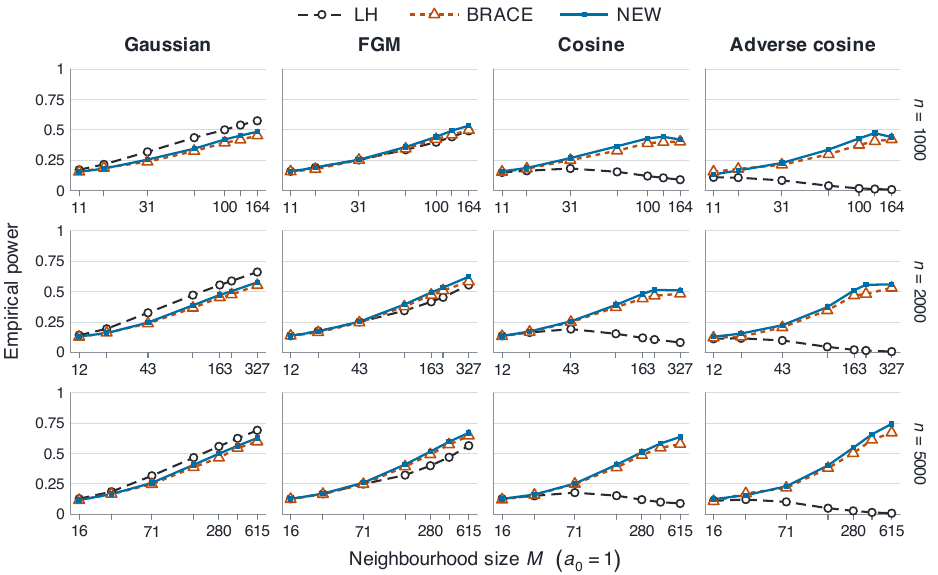}
\caption{Power at fixed $\xi(C_\theta)=s_{n,M_0}$ as a function of $M$
on a logarithmic scale.}
\label{sim:fig:m1}
\end{figure}

\begin{figure}[!ht]
\centering
\includegraphics[width=\linewidth]{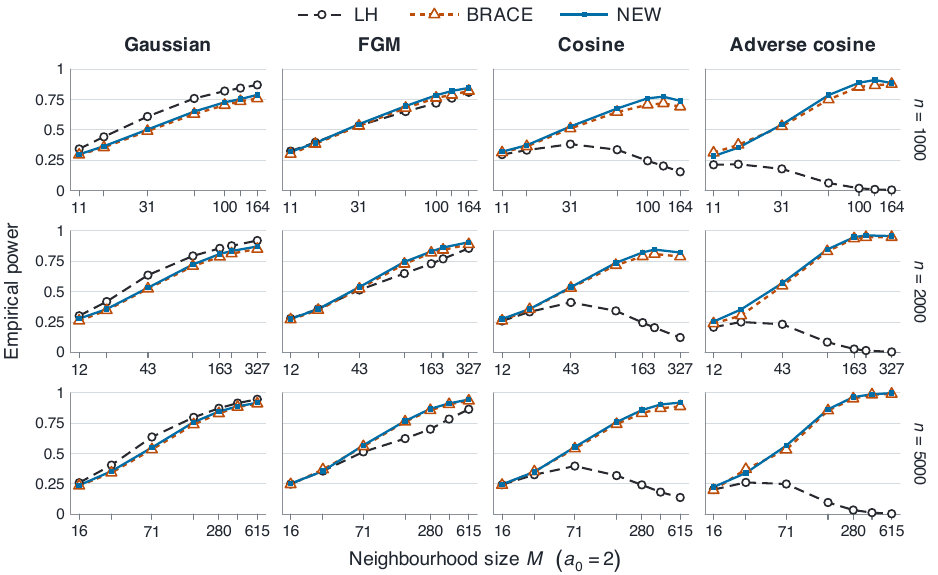}
\caption{Power at fixed $\xi(C_\theta)=2s_{n,M_0}$ as a function of $M$
on a logarithmic scale.}
\label{sim:fig:m2}
\end{figure}

For $n=1000,2000,5000$, let $M_0=31,43,71$, respectively. We fix
$\xi(C_\theta)=a_0s_{n,M_0}$ and evaluate all seven neighbourhoods
on the samples used in Figure~\ref{sim:fig:12} at $a=a_0\in\{1,2\}$.
Figures~\ref{sim:fig:m1} and~\ref{sim:fig:m2} show the results for
$a_0=1$ and $a_0=2$, respectively.

For the Gaussian and FGM copulas, the power of LH increases
with $M$ when the alternative is held fixed. Under Gaussian alternatives, LH remains competitive and can achieve
slightly higher power than BRACE and NEW. Although the regular-graph
tests have an asymptotically lower detection boundary, the slow
divergence of the detection boundary ratio in
\eqref{gr:eq:rate-improvement} makes this theoretical advantage
difficult to observe at the sample sizes considered here. Under FGM alternatives,
both regular-graph tests achieve higher power for large $M$.
For the cosine copula, the power of LH exhibits nonmonotone
behaviour, reaching its maximum at an intermediate neighbourhood
size. For the adverse cosine copula, its power drops to nearly
zero as $M$ increases, whereas both BRACE and NEW achieve high
power. Overall, NEW generally outperforms BRACE across the
simulation settings, as illustrated in  Table \ref{sim:tab:contrasts}. These findings are in broad agreement
with our theoretical results.

\begin{table}[!ht]
\centering
\caption{Paired differences in power, NEW minus BRACE, in percentage
points at $a_0=2$. Parentheses give Monte Carlo standard errors.}
\label{sim:tab:contrasts}
\smallskip
\small
\begin{tabular*}{\linewidth}{@{\extracolsep{\fill}}rrrrrr@{}}
\toprule
$n$ & $M$ & Gaussian & FGM & Cosine & Adverse cosine\\
\midrule
1000 & 31 & $1.3$ (0.6) & $1.4$ (0.6) & $1.7$ (0.6) & $1.4$ (0.7) \\
 & 100 & $2.3$ (0.5) & $2.2$ (0.4) & $5.3$ (0.5) & $3.4$ (0.5) \\
 & 164 & $3.1$ (0.4) & $2.5$ (0.4) & $4.8$ (0.5) & $0.8$ (0.4) \\
\addlinespace[2pt]
2000 & 43 & $0.8$ (0.6) & $1.4$ (0.6) & $0.7$ (0.6) & $2.2$ (0.7) \\
 & 163 & $2.4$ (0.4) & $1.1$ (0.4) & $3.3$ (0.5) & $1.1$ (0.4) \\
 & 327 & $2.1$ (0.4) & $1.7$ (0.3) & $3.3$ (0.4) & $0.9$ (0.3) \\
\addlinespace[2pt]
5000 & 71 & $1.6$ (0.6) & $1.0$ (0.6) & $1.3$ (0.6) & $3.4$ (0.7) \\
 & 280 & $1.6$ (0.4) & $1.2$ (0.4) & $2.6$ (0.4) & $1.3$ (0.3) \\
 & 615 & $0.7$ (0.3) & $1.0$ (0.3) & $3.1$ (0.4) & $0.7$ (0.1) \\
\bottomrule
\end{tabular*}
\end{table}

\section{Concluding remarks}
\label{sec:discussion}

Our analysis reveals that increasing the number of comparisons
need not improve the ability of a rank test to detect weak
dependence. For the boosted Chatterjee rank test, the treatment
of boundary observations introduces an additional source of
variation under independence and linear signals under local
alternatives. Depending on the underlying dependence structure,
these signals may enhance power, vanish by symmetry or even
counteract the positive quadratic signal. This explains why
copula alternatives with identical population Chatterjee
correlations can have different detection boundaries, and why
the power of the boosted test may deteriorate as the neighbourhood
size increases. The distinct logarithmic gains under Gaussian
and Student-$t$ alternatives further illustrate the role of
tail behaviour in determining detection ability.

Degree regularity provides a simple way to eliminate these
boundary effects. By ensuring that each observation participates
in the same number of comparisons, regular comparison graphs
remove both the linear Hoeffding projection under independence
and the linear drift under local alternatives. Under a mild
locality condition and suitable conditions on the copula path,
the resulting detection boundary is of order $(nd_n)^{-1/4}$,
regardless of the particular graph construction. In contrast
to the nonmonotone detection rates of the original boosted test,
this rate improves as the common degree $d_n$ increases within
the sublinear range.

Although local regular graphs of the same degree share the
same first-order local power, their finite-sample performance
can differ substantially. Our analysis of quadratic signal
attenuation provides a statistical justification for favouring
short comparisons. The proposed graph construction achieves
both degree regularity and optimal locality, and is asymptotically
minimax in terms of quadratic signal loss over the specified
Lipschitz class. Compared with the blockwise clique graph
underlying BRACE, our construction reduces the graph-dependent
worst-case signal loss by a factor approaching two at matched
diverging sublinear degrees. This provides an explanation for
the power gains of NEW observed in our numerical studies.

An important question for future research is how to select
the comparison degree in a data-driven manner. Although our
asymptotic theory favours larger sublinear degrees, increasing
the degree can also introduce longer comparisons and hence
greater signal attenuation at a given sample size. The optimal
choice may  depend on the underlying dependence
structure. Our exact covariance formula and joint Gaussian
limits provide a starting point for combining tests based on
multiple comparison graphs. Developing an adaptive procedure
that maintains the nominal significance level while exploiting
the advantages of different comparison degrees would be a
natural direction for further investigation.

\section*{Acknowledgements}
During the preparation of this work, the authors used OpenAI's ChatGPT (GPT-6) to improve the language,  help to develop code, and assist in checking the mathematical arguments. After using this tool, the authors reviewed and edited the content as needed and take full responsibility for the content of the manuscript.


\begin{thebibliography}{99}

\bibitem[Ansari and Rockel(2024)]{AnsariRockel2024}
Ansari, J., and Rockel, M. (2024).
\newblock Dependence properties of bivariate copula families.
\newblock \emph{Dependence Modeling}, 12(1), 20240002.

\bibitem[Boucheron et~al.(2013)Boucheron, Lugosi, and Massart]{BoucheronLugosiMassart2013}
Boucheron, S., Lugosi, G., and Massart, P. (2013).
\newblock \emph{Concentration Inequalities: A Nonasymptotic Theory of Independence}.
\newblock Oxford University Press, Oxford.

\bibitem[Brown(1971)]{Brown1971}
Brown, B.~M. (1971).
\newblock Martingale central limit theorems.
\newblock \emph{Annals of Mathematical Statistics}, 42(1), 59--66.

\bibitem[Chatterjee(2021)]{Chatterjee2021}
Chatterjee, S. (2021).
\newblock A new coefficient of correlation.
\newblock \emph{Journal of the American Statistical Association},
116(536), 2009--2022.

\bibitem[Deb et~al.(2020)Deb, Ghosal, and Sen]{DebGhosalSen2020}
Deb, N., Ghosal, P., and Sen, B. (2020).
\newblock Measuring association on topological spaces using kernels and
geometric graphs.
\newblock arXiv preprint \href{https://arxiv.org/abs/2010.01768}{arXiv:2010.01768}.

\bibitem[Dette et~al.(2013)Dette, Siburg, and Stoimenov]
{DetteSiburgStoimenov2013}
Dette, H., Siburg, K.~F., and Stoimenov, P.~A. (2013).
\newblock A copula-based non-parametric measure of regression
dependence.
\newblock \emph{Scandinavian Journal of Statistics},
40(1), 21--41.

\bibitem[Fuchs(2026)]{Fuchs2026}
Fuchs, S. (2026).
Chatterjee's rank correlation under Student-$t$ dependence.
\emph{arXiv preprint arXiv:2611.37266}.

\bibitem[Jebara et al.(2009)]{JebaraWangChang2009}
Jebara, T., Wang, J., and Chang, S.-F. (2009).
Graph construction and $b$-matching for semi-supervised learning.
\textit{Proceedings of the 26th International Conference on Machine Learning},
441--448.

\bibitem[Lin and Han(2023)]{LinHan2023}
Lin, Z., and Han, F. (2023).
\newblock On boosting the power of Chatterjee's rank correlation.
\newblock \emph{Biometrika}, 110(2), 283--299.

\bibitem[Ngou et~al.(2026)Ngou, Li, Lin, and Cai]{NgouLiLinCai2026}
Ngou, M.~H., Li, Y., Lin, Z., and Cai, Z. (2026).
\newblock BRACE: Blockwise rank aggregation for correlation estimation.
\newblock arXiv preprint \href{https://arxiv.org/abs/2609.28269}{arXiv:2609.28269}.

\bibitem[Pham et~al.(1989)Pham, M{\"o}cks, and Sroka]{PhamMocksSroka1989}
Pham, D.~T., M{\"o}cks, J., and Sroka, L. (1989).
\newblock Asymptotic normality of double-indexed linear permutation statistics.
\newblock \emph{Annals of the Institute of Statistical Mathematics},
41(3), 415--427.

\bibitem[Saumard(2019)]{Saumard2019}
Saumard, A. (2019).
\newblock Weighted Poincar\'e inequalities, concentration inequalities and
tail bounds related to Stein kernels in dimension one.
\newblock \emph{Bernoulli}, 25(4B), 3978--4006.

\bibitem[Zhang(2026)]{Zhang2026}
Zhang, Q. (2026).
\newblock On the connections between Chatterjee's correlation and rank
distance correlation.
\newblock \emph{Journal of Nonparametric Statistics}, 38(3), 938--955.

\end{thebibliography}
\end{document}